\documentclass[11pt,a4paper]{article}
\usepackage[T1]{fontenc}
\usepackage{lmodern,amsmath,amssymb,amsthm,booktabs,geometry,fancyhdr,xcolor,microtype,hyperref}
\definecolor{navy}{HTML}{142F48}
\definecolor{teal}{HTML}{00685F}
\hypersetup{colorlinks=true,urlcolor=teal,linkcolor=teal,citecolor=teal,
pdftitle={Polynomial Binomid Sequences: Finiteness and Classification in Degree Three},pdfauthor={S. Voloshyn}}
\newcommand{\Z}{\mathbb Z}

\newtheorem{thm}{Theorem}[section]
\newtheorem{prp}[thm]{Proposition}

\begin{document}
\thispagestyle{plain}
\begin{center}
{\LARGE\bfseries\color{navy}Polynomial Binomid Sequences:\\[4pt]Finiteness and Classification in Degree Three\par}
\bigskip
{\large S.~Voloshyn\par}
\medskip
{\small 20 December 2026\par}
\end{center}
\begin{abstract}
For a polynomial $T$ normalized by $T(1)=1$ we study integrality
of the generalized binomial coefficients formed from products of
its values. The Maynard--Rudnick lower bound for least common multiples
forces complete splitting. We prove finite bounds on the factors and
give a decision procedure using residue comparisons and finite graphs.
For degree three we obtain seven positive and two further signed
polynomials, addressing Open Problem 27 of Shapiro in this normalization.
We prove that zero is a root of maximal multiplicity, give a
hand-checkable classification, and supply the missing signed
quadratic in the published Theorem 26.
\end{abstract}
\section{A finite test for polynomial factorials}\label{sec:finite}
Let $T$ be a nonconstant polynomial of degree $p$ with
$T(j)\ne0$ for every positive integer $j$. Set
\[
 d_0=1,\qquad d_j=\prod_{k=1}^j T(k),\qquad
 D_T(i,j)=\frac{d_{i+j}}{d_i d_j}\quad(i,j\ge0).
\]
Replacing $T$ by a nonzero scalar multiple changes no entry, so we
normalize $T(1)=1$. Then $D_T(1,j-1)=T(j)$ and $T$ is recovered
from the array. Following Shapiro \cite[Definitions 1 and 2]{shapiro},
call $T$ \emph{binomid} if every $D_T(i,j)$ is an integer. For other
generalizations of the factorial see \cite{bhargava}. This
section allows signed nonzero values. The positive case requires
$T(j)>0$ for every $j\ge1$.

\begin{thm}[Finiteness and decision]\label{th:finite}
For each exact degree $p\ge1$ the normalized binomid polynomials form
an effectively computable finite set. Each satisfies $T(0)=0$
and has the form
\begin{equation}\label{eq:finiteprod}
 T(x)=\prod_{\nu=1}^p\frac{a_\nu x+b_\nu}{a_\nu+b_\nu},
 \qquad 1\le a_\nu\le p,\quad
 \gcd(a_\nu,b_\nu)=1,\quad
 0<\left|\prod_\nu(a_\nu+b_\nu)\right|\mid p! .
\end{equation}
If $a_\nu=p$ then $b_\nu\le0$.
For $p\ge2$, if
$T(-1-x)=(-1)^pT(x)$, then every slope satisfies
$a_\nu\le\max(2,p-2)$.
\end{thm}

\begin{proof}[Proof of the finite bounds]
The first column makes $T$ integer-valued. For fixed $n\ge1$,
the polynomial
\[
 C_n(y)=\prod_{k=1}^n\frac{T(y+k)}{T(k)}
\]
takes the integral values $D_T(i,n)$ for $i\ge0$. Finite differences
express it as an integral linear combination of $\binom{y}{k}$, so
it takes integer values at every integer. In particular
\[
 C_n(-1)=\frac{T(0)}{T(n)}\in\Z .
\]
This tends to zero as $n$ grows, forcing $T(0)=0$.
Thus reflection also forces $T(-1)=0$ whenever it is imposed.
The same binomial basis expansion for $T(1+y)$ gives
$p!\,T\in\Z[x]$ (see also \cite{cahenchabert}). Write $T=P/P(1)$ with $P$ primitive
integral of positive leading coefficient. Thus $|P(1)|\mid p!$.

If a prime $\ell$ divides $P(j)$, every interval of $j$ consecutive
positive indices contains an index at which $\ell$ divides $P$.
Indeed, binomid integrality means that the product on that interval
is a multiple of the product on $1,\ldots,j$, since the normalizing
constants cancel. In a period modulo $\ell$ there are at most $p$
distinct roots by primitivity. Each cyclic gap is at most $j$, so
\begin{equation}\label{eq:gap}
 \ell\le pj,\qquad
 \ell\le (p-1)j+1\quad\text{if }P(0)=P(-1)=0 .
\end{equation}
The improvement uses the adjacent roots $-1,0$.

If $P$ had an irreducible integral factor $H$ of degree $e\ge2$,
every prime dividing $\prod_{j\le N}H(j)$ would be at most $pN$.
Each prime contributes at most $\log(CN^e)$ to the logarithm of the
least common multiple of the absolute values, since $|H(j)|\le CN^e$.
The elementary bound $\pi(pN)=O_p(N/\log N)$ gives a total $O(N)$.
This contradicts the Maynard--Rudnick lower bound
$\gg_H N\log N$ \cite[arXiv version, Theorem~1.2]{mr}.
Hence $P$ splits into primitive linear factors by Gauss's lemma.
For the quadratic asymptotic see Cilleruelo \cite{cilleruelo}.
Sah \cite[Theorem~1.3]{sah} strengthens the general lower bound.

For a factor $ax+b$ with $a>0$, take arbitrarily large primes
$\ell\equiv b\bmod a$ by Dirichlet's theorem and set
$j=(\ell-b)/a$. The first bound in \eqref{eq:gap} gives
$(a-p)j\le-b$, hence $a\le p$ and $b\le0$ if $a=p$.
In the reflected case the second gives $(a-p+1)j\le1-b$,
hence $a\le p-1$ and $b\le1$ if $a=p-1$.
In that equality case the reflected factor $ax+a-b$ would
also require $a-b\le1$, forcing $a\le2$. This proves all bounds.
Since each $|a_\nu+b_\nu|\le p!$, the list is finite. The next
two steps prove decidability for every member.
\end{proof}

\subsection{All sufficiently large primes}
Consider a candidate \eqref{eq:finiteprod} satisfying the
standing hypothesis that its primitive numerator $P$ has no positive
integer root. For a prime power $M=\ell^k$
and a factor with $\ell\nmid a_\nu$ let $r_\nu(M)\in[1,M]$ be the
position of its unique zero modulo $M$. Factors with $\ell\mid a_\nu$
have no hit. Count repeated factors separately. Write
\[
 H_M(n)=\sum_{\nu:\ell\nmid a_\nu}
 \left\lfloor\frac{n+M-r_\nu(M)}M\right\rfloor,\qquad
 \Delta_M(i,j)=H_M(i+j)-H_M(i)-H_M(j).
\]
Counting prime powers in the products gives
$v_\ell(D_T(i,j))=\sum_{k\ge1}\Delta_{\ell^k}(i,j)$.
These floor sums parallel Landau's criterion for factorial ratios
\cite[arXiv version, Theorem~3.1]{bober}. Here the shifts depend on
the prime power $M$. Bober's classification
\cite[arXiv version, Theorem~1.2]{bober} concerns balanced factorial
ratios with one more factorial in the denominator than in the numerator.
Each defect is periodic separately in the two indices modulo $M$.
Its minimum is reached with each index zero or a hit position.
Indeed reducing an index to the preceding jump of $H_M$ can
only decrease the defect. Zero gives defect zero.

Set $A=\operatorname{lcm}_\nu a_\nu$,
$C=\max_\nu |b_\nu|A/a_\nu$ and $B=\max(1,\max a_\nu,3C)$.
For $M>B$ coprime to $A$ the position is
\[
 r_\nu(M)=(k_\nu M-b_\nu)/a_\nu,\qquad
 1\le k_\nu\le a_\nu,\qquad k_\nu M\equiv b_\nu\bmod a_\nu .
\]
For $a_\nu=1$ use $b_\nu\ge0$ since positive integer roots have
been excluded. On a unit residue class modulo $A$ all comparisons
of two hits, and of a sum of two hits with a hit or a hit plus
$M$, are constant above $B$. After multiplying by $A$, the slope
is integral and the constant term has absolute value at most $3C$.
Thus one test modulus in each unit class suffices, using these same
formulas also for composite representatives. If all tests pass,
all primes $\ell>B$ contribute nonnegative valuations.

Conversely, if a comparison test gives a negative defect, choose
arbitrarily large primes in its class. At the two offending positions,
$i+j\le2\ell$. For large enough $\ell$ every nonzero factor value
up to this index has absolute value less than $\ell^2$. No higher
power can compensate the defect. This proves necessity.

\subsection{The finitely many remaining primes}
For each prime $\ell\le B$ we use a finite directed graph reading
the digits of $i,j$ from least to most significant. For $T(x)=x$
the graph counts the carries in Kummer's theorem \cite[p.~116]{kummer}.
Knuth and Wilf \cite{knuthwilf} give a carry formula for regularly
divisible sequences. We do not assume such divisibility. For instance,
$T(x)=x(x+1)/2$ is binomid by Proposition~\ref{pr:quadraticlist},
yet $T(2)=3\nmid 10=T(4)$. In general each edge records a signed
defect. We test their sum over all powers of $\ell$.

Retain the active factors $\ell\nmid a$. For each let
$R_k=r(\ell^k)-1$, with $R_0=0$, and store
$c_k=(aR_k+a+b)/\ell^k$. Its initial value is $a+b$.
The next root digit $d$ is the unique $0\le d<\ell$ satisfying
$c_k+ad\equiv0\bmod\ell$, and $c_{k+1}=(c_k+ad)/\ell$.
These integers are bounded by $\max(|a+b|,a)$ in absolute value.
For each of $i,j,i+j$ store the bit saying its low $k$ digits
as an integer exceed $R_k$. All bits start at zero. A new digit
above or below $d$ sets or clears the bit. Equality preserves it.
Store also the ordinary addition carry, initially zero.
The $c_k$ for each factor evolve independently of the input digits.
Together their bounded integer ranges, the comparison bits and
the carry give a finite state space.
After each input pair update the sum digit and the carry by
ordinary addition. The edge weight is
\[
 \#\{\text{active factors}\}\cdot\text{new carry}
   +\sum_\nu(e_{i+j,\nu}-e_{i,\nu}-e_{j,\nu})
\]
using the new bits. This is exactly the next defect, by the floor
formula for $H_M$. Edges with the same endpoints have the same weight.

A terminal state has zero carry and all bits zero. Appending zeros
there preserves these conditions. From any reachable state repeated
zero padding reaches a terminal state, since all positions $r(\ell^k)$
eventually exceed any fixed positive index in the absence of positive
integer roots. Thus a negative valuation exists precisely when the
reachable graph contains a negative cycle or a negative-weight path
from the start to a terminal state. Shortest paths settle both tests.
This completes the proof of Theorem~\ref{th:finite}.

\subsection{Restrictions on the roots}
The large-prime test has two useful consequences. They reduce the
cubic classification to a short calculation by hand.

\begin{prp}\label{pr:limits}
For a normalized binomid polynomial of positive degree $p$, the
multiplicity of zero is at least the multiplicity of every other root.
If a primitive factor has slope $p$, the multiset of all slopes is
\[
 \left\{p/\gcd(h,p):1\le h\le p\right\}.
\]
\end{prp}
\begin{proof}
For all sufficiently large primes $\ell$, $H_\ell$ is superadditive
by the large-prime test. In that test it is enough to choose $\ell$
larger than all slopes and so large that the factor values up to
$2\ell$ have absolute value below $\ell^2$. Distinct rational roots
remain distinct modulo $\ell$ after finitely many primes are excluded.
Write $\mu(t)=H_\ell(t)-H_\ell(t-1)$ for $1\le t\le\ell$. Then
\[
 0\le\Delta_\ell(\ell-1,t)=\mu(\ell)-\mu(t).
\]
The first term on the right counts the multiplicity at zero.

Let $r_1\le\cdots\le r_p=\ell$ be the hit positions. Since
$H_\ell(k\ell)=kp$, superadditivity gives
$\ell H_\ell(n)\le H_\ell(\ell n)=pn$, hence $r_h\ge h\ell/p$.
For a factor $px+b$ choose primes $\ell\equiv b\bmod p$.
The position $r=(\ell-b)/p$ is a hit for large $\ell$ since $b\le0$.
Now $H_\ell(hr)\ge h$ so $h\ell/p\le r_h\le hr$.
Thus $r_h/\ell\to h/p$. Each factor $ax+b'$ gives a ratio
$k/a+O(1/\ell)$ with $\gcd(k,a)=1$ by the position formula.
Passing to a subsequence fixing all $k$ and the ordering identifies
the denominators of the limits with the slopes, as asserted.
\end{proof}

\section{The unrestricted cubic list}\label{sec:shapiro}
In the published version of Shapiro \cite[Section 4.3, p.~17]{shapiro}
the quadratic classification is Theorem~26 and the cubic question is
Open Problem~27. The preprint lists them as Theorem~25 and the
following remark. We use the normalization $T(1)=1$. Every
unnormalized example is a nonzero integer multiple of a normalized
one, since the first column consists of $T(n)/T(1)$ before normalization.

\paragraph{A test for lists of hits.}
For any prime power $M$ list the positions of the active factors
in increasing order with repetitions, then continue periodically
by adding $M$. If $h_i$ is the position of the $i$th hit, then
$H_M$ is superadditive exactly when $h_{i+j}\le h_i+h_j$
for all positive $i,j$. Necessity follows by evaluating at the two
hit positions. For sufficiency take $i=H_M(u)$, $j=H_M(v)$.
A zero count gives the inequality immediately. For $d$ active
factors $h_{i+d}=h_i+M$, and $h_d=M$ because $x$ is a factor.
Thus only $1\le i,j<d$ need testing. A list of one hit always works.
For two hits $r,M$ the test is $2r\ge M$. For three $r,s,M$ it is
\begin{equation}\label{eq:hitthree}
 2r\ge s,\qquad r+s\ge M,\qquad 2s\ge M+r .
\end{equation}
Passing these tests at every prime power suffices for integrality.

\begin{prp}[Degree two]\label{pr:quadraticlist}
The normalized quadratics are exactly
\[
 x^2,\qquad x(x+1)/2,\qquad x(2x-1),\qquad x(3-2x).
\]
\end{prp}
\begin{proof}
After removing one $x$, the remaining primitive factor $ax+b$ has
$a\le2$ and $|a+b|\mid2$. Coprimality and the absence of positive
integer zeros leave $x,x+1,2x-1,2x-3$. Alongside the hit $M$
their positions when active are $M,M-1,(M+1)/2,(M+3)/2$,
respectively. Each is at least $M/2$. At powers of two the last
two factors are inactive. This proves sufficiency.
\end{proof}

Theorem 26 of \cite{shapiro} as stated omits $x(3-2x)$.
Its values begin $1,-2,-9,-20,\ldots$ and $3-2n$ is odd. Thus all terms are
nonzero integers as required in \cite[pp.~1--2]{shapiro}.
The positive list in degree two is unchanged.

\begin{thm}\label{th:cubiclist}
There are nine normalized cubics with nonzero integer values and
integral generalized binomial coefficients. Seven are positive on
the positive integers. The positive ones are
\[
 \begin{gathered}
 x^3,\quad x^2(x+1)/2,\quad x^2(2x-1),\quad
 x(x+1)(x+2)/6,\quad x(x+1)(2x+1)/6,\\
 x(3x-2)(3x-1)/2,\qquad x(3x-5)(3x-4)/2 .
 \end{gathered}
\]
The two further signed cases are $x^2(3-2x)$ and
$-x(3x-4)(3x-2)$.
\end{thm}
\begin{proof}
\emph{Necessity.} Remove one compulsory factor $x$ and ignore
the normalizing constant. For each remaining primitive factor
$ax+b$, write $c=a+b$. Then $|c_1c_2|\mid6$,
$\gcd(a,c)=1$ and $c>0$ for $a=1$. Thus the possible intercepts are
\[
\begin{array}{c|l}
 a& b\\\hline
 1&0,1,2,5\\
 2&-5,-3,-1,1\\
 3&-5,-4,-2,-1
\end{array}
\]
If a slope is three, Proposition~\ref{pr:limits} forces both remaining
slopes to be three, with opposite nonzero intercepts modulo three
since their limiting positions are $1/3,2/3$ on a suitable prime
subsequence. Two slopes of two are impossible. Their positions both
have ratio to $M$ tending to $1/2$ along large primes, whereas the
second must be at least $2M/3$.

For each remaining pair of slopes the table gives all unordered
intercept pairs after the divisibility condition, the residue
condition just derived for slopes $(3,3)$, and the three
tests $P(1)\mid P(k)$ for $k=2,3,4$, where
$P(x)=x(a_1x+b_1)(a_2x+b_2)$. To reproduce each row multiply
$k(a_1 k+b_1)(a_2 k+b_2)$ at these three integers. For equal slopes
we list each pair once.
\[
\begin{array}{c|l}
 (a_1,a_2)&(b_1,b_2)\\\hline
 (1,1)&(0,0),(0,1),(1,2)\\
 (1,2)&(0,-3),(0,-1),(1,-5),(1,-3),(1,-1),(1,1),(2,-1),(5,-1)\\
 (3,3)&(-5,-4),(-4,-2),(-2,-1)
\end{array}
\]
Five of these fourteen fail on the diagonal. Below $a_1=1$,
$a_2=2$, and the last row gives the reduced denominator of
$\prod_{k=n+1}^{2n}P(k)/\prod_{k=1}^{n}P(k)$.
\[
\begin{array}{c|ccccc}
 (b_1,b_2)&(1,-5)&(1,-3)&(1,-1)&(2,-1)&(5,-1)\\
 n&6&4&2&3&3\\
 \text{denominator}&7&5&3&5&2
\end{array}
\]
Normalization of the nine survivors gives the stated list.

\emph{Sufficiency.} For any steps $T,U$ one has $D_{TU}=D_T D_U$
entrywise. The four cubics divisible by $x^2$ are $x$ times the
four quadratics in Proposition~\ref{pr:quadraticlist}. The step
$x$ gives the ordinary binomial coefficients. The remaining triples have the following
first two positions when all three factors are active.
\[
\begin{array}{c|cc}
\text{factors besides }x &r&s\\\hline
(x+1)(x+2),\ M\ge3&M-2&M-1\\
(x+1)(2x+1),\ M\text{ odd}&(M-1)/2&M-1\\\hline
(3x-2)(3x-1),\ M\equiv1\ (3)&(M+2)/3&(2M+1)/3\\
\phantom{(3x-2)(3x-1),\ } M\equiv2\ (3)&(M+1)/3&(2M+2)/3\\
(3x-5)(3x-4),\ M\equiv1\ (3)&(M+5)/3&(2M+4)/3\\
\phantom{(3x-5)(3x-4),\ } M\equiv2\ (3),\ M>2&(M+4)/3&(2M+5)/3\\
(3x-4)(3x-2),\ M\equiv1\ (3)&(M+2)/3&(2M+4)/3\\
\phantom{(3x-4)(3x-2),\ } M\equiv2\ (3)&(M+4)/3&(2M+2)/3
\end{array}
\]
For $M=2$ the exceptional pairs for $(x+1)(x+2)$ and
$(3x-5)(3x-4)$ are both $(1,2)$. The product $(3x-4)(3x-2)$
gives $(2,2,2)$ including $x$, as in the last row.
A prime power congruent to $1$ modulo three is at least four.
At even $M$ the second row reduces to $M-1,M$. For the last three
products at powers of three only $M$ remains.
Substitution in \eqref{eq:hitthree} and the two-hit test proves
integrality in every case.
\end{proof}

\paragraph{Indecomposability.}
Use multiplication of normalized binomid polynomials, with unit $1$.
A simple zero at the origin forces indecomposability since each
nonconstant factor must vanish there. Thus exactly five of the
nine cubics are indecomposable. This also gives examples in
every positive degree without reflection. Shapiro's polynomial
$H_m(x)=\binom{mx}{m}$ has a simple zero at zero and
$D_{H_m}(i,j)=\binom{m(i+j)}{mi}$ by telescoping
\cite[Section 4.3]{shapiro}. These examples do not impose the
additional reflection $T(-1-x)=(-1)^pT(x)$, which forces a second
root at $-1$. The sharper reflected bound in
Theorem~\ref{th:finite} restricts the extra root pairs in this
subclass. For example, in degree four their denominators are at
most two.

\end{document}